\documentclass[12pt]{amsart}
\usepackage{amssymb,amsmath,amsfonts,latexsym}
\usepackage{bm}
\usepackage{charter}
\usepackage{array,graphics,color}
\usepackage{comment}
\usepackage{bm}
\usepackage{tikz-cd}
\numberwithin{equation}{section}
\usepackage{graphicx}
\usepackage{float}
\usepackage{pstricks}
\usepackage{amscd} 
\usepackage{amsmath}
\usepackage{amsxtra}
\usepackage{tikz}
\usepackage{tikz-cd}
\usepackage[T1]{fontenc}
\usepackage[utf8]{inputenc}
\usepackage{lipsum}
\usepackage{tikz}
\usetikzlibrary{arrows}
\usetikzlibrary{calc}

\newtheorem{dummy}{Theorem} 
\newenvironment{spdht}[1][]
  {%
   \begin{dummy}[\bf Spectral dichotomy-Hartogs triangle]}
  {\end{dummy}}
\newtheorem{dummyprop}{Proposition}
\newenvironment{SDCI}
  {%
   \begin{dummyprop}[\bf Dichotomy--commuting isometries]}
  {\end{dummyprop}}

\usepackage{amsfonts,amssymb,amsmath,amsthm}
\usepackage{url}
\usepackage{enumerate}
\theoremstyle{plain}
\newtheorem{theorem}{Theorem}[section]

\newtheorem{lemma}[theorem]{Lemma}
\newtheorem{proposition}[theorem]{Proposition}
\newtheorem{corollary}[theorem]{Corollary}

\theoremstyle{definition}
\newtheorem{definition}[theorem]{Definition}

\newtheorem{example}[theorem]{Example}

\theoremstyle{remark}
\newtheorem{remark}[theorem]{Remark}

\numberwithin{equation}{section}

\newlength{\struh}
\newlength{\textminustop}
\usepackage{mathrsfs}
\usepackage{epsfig}
\usepackage[active]{srcltx}

\newcommand{\ncom}{\newcommand}
\ncom{\bq}{\begin{equation}}
\ncom{\eq}{\end{equation}}
\ncom{\beqn}{\begin{eqnarray*}}
\ncom{\eeqn}{\end{eqnarray*}}
\ncom{\beq}{\begin{eqnarray}}
\ncom{\eeq}{\end{eqnarray}}
\ncom{\nno}{\nonumber}
\ncom{\rar}{\rightarrow}
\ncom{\Rar}{\Rightarrow}
\ncom{\noin}{\noindent}
\ncom{\bc}{\begin{centre}}
\ncom{\ec}{\end{centre}}
\ncom{\sz}{\scriptsize}
\ncom{\rf}{\ref}
\ncom{\sgm}{\sigma}
\ncom{\Sgm}{\Sigma}
\ncom{\dt}{\delta}
\ncom{\Dt}{Delta}
\ncom{\lmd}{\lambda}
\ncom{\Lmd}{\Lambda}
\ncom{\eps}{\epsilon}
\ncom{\pcc}{\stackrel{P}{>}}
\ncom{\dist}{{\rm\,dist}}
\usepackage{cite}
\ncom{\sspan}{{\rm\,span}}
\ncom{\im}{{\rm Im\,}}
\ncom{\sgn}{{\rm sgn\,}}
\ncom{\ba}{\begin{array}}
\ncom{\ea}{\end{array}}
\ncom{\eop}{\hfill{{\rule{2.5mm}{2.5mm}}}}
\ncom{\eoe}{\hfill{{\rule{1.5mm}{1.5mm}}}}
\ncom{\eof}{\hfill{{\rule{1.5mm}{1.5mm}}}}
\ncom{\hone}{\mbox{\hspace{1em}}}
\ncom{\htwo}{\mbox{\hspace{2em}}}
\ncom{\hthree}{\mbox{\hspace{3em}}}
\ncom{\hfour}{\mbox{\hspace{4em}}}
\ncom{\hsev}{\mbox{\hspace{7em}}}
\ncom{\vone}{\vskip 2ex}
\ncom{\vtwo}{\vskip 4ex}
\ncom{\vonee}{\vskip 1.5ex}
\ncom{\vthree}{\vskip 6ex}
\ncom{\vfour}{\vspace*{8ex}}
\ncom{\norm}{\|\;\;\|}
\ncom{\integ}[4]{\int_{#1}^{#2}\,{#3}\,d{#4}}
\ncom{\inp}[2]{\langle{#1},\,{#2} \rangle}
\ncom{\Inp}[2]{\Langle{#1},\,{#2} \Langle}
\ncom{\vspan}[1]{{{\rm\,span}\#1 \}}}
\ncom{\dm}[1]{\displaystyle {#1}}

\keywords{Commuting isometries, Hartogs triangle, core operator, Taylor spectrum}

\subjclass[2020]{47A13, 47B20}

\begin{document}
\title[Spectral Dichotomy]{A spectral dichotomy for commuting isometries via negative Hartogs triangle core operator}

 \author[S. Jain]{Shubham Jain}
 \address{Indian Statistical Institute, Statistics and Mathematics Unit, 8th Mile, Mysore Road, Bangalore, 560059, India}
\email{shubhamjain\_pd@isibang.ac.in, shubhamjain4343@gmail.com}
\begin{abstract}
Let the Taylor spectrum $\sigma(\boldsymbol{T})$ be contained in the closed Hartogs triangle $\overline{\triangle_H} = \{(z_1, z_2) \in \mathbb{C}^2 : |z_1| \le |z_2| \le 1\}$, and suppose that the left spectrum of $T_2$ is contained in $\{z \in \mathbb{C} : |z| = 1\}$, where $\boldsymbol{T} = (T_1, T_2)$ is a pair of commuting bounded linear operators. If the Hartogs triangle core operator
\begin{align*}
  H(\boldsymbol{T}) := T_2 T_2^* - T_1 T_1^* - T_2^2 T_2^{*2} + T_1 T_2 T_1^* T_2^*  
\end{align*}

is negative, then either $\sigma(\boldsymbol{T}) = \overline{\triangle_H}$ or $\sigma(\boldsymbol{T}) \subseteq \partial\triangle_H$. As an application, we obtain a spectral dichotomy for the essential and Weyl spectra of a pair of commuting isometries with negative Hartogs triangle core operator. We also provide several consequences of this dichotomy, together with an illustrative example. Finally, we show that a similar spectral dichotomy holds for a broader class of domains in $\mathbb{C}^2$, including generalized Hartogs triangles and certain monomial polyhedra.
\end{abstract}
\maketitle
\section{Introduction}
It follows from \cite[Lemma~1.21]{AS1995} that the spectrum of an isometry $V$ satisfies the dichotomy
\begin{align*}
\sigma(V)\subseteq \partial\mathbb{D}
\quad \text{or} \quad
\sigma(V)=\overline{\mathbb{D}}.
\end{align*}
An analogous spectral dichotomy for the Taylor spectrum of a pair of commuting isometries was established in \cite[Corollary~1.5]{BCG2024} under a certain condition.
\begin{theorem} \label{bidisccounter}
    Let $\boldsymbol{V}=(V_1, V_2)$ be a pair of commuting isometries such that $$C(\boldsymbol{V})=I-V_2V_2^*-V_1V_1^*+V_1V_2V_1^*V_2^* \leq 0.$$ Then either $\sigma(\boldsymbol{V}) =\overline{\mathbb D}^2$ or $\sigma(\boldsymbol{V}) \subseteq \partial\mathbb D^2.$
\end{theorem}

Introduced by Taylor \cite{T1970}, the Taylor joint spectrum is a fundamental notion in multivariable operator theory and an important tool in the study of commuting tuples of operators. Even though the proof of the one-variable spectral dichotomy is simple, its value, as well as that of its bidisc counterpart (see Theorem \ref{bidisccounter}), lies in its consequences for spectral and Fredholm theory, particularly in locating the Taylor essential and Weyl spectra and ruling out intermediate spectral sets. In two variables, however, the Taylor joint spectrum of a commuting pair of isometries $\boldsymbol{V} = (V_1, V_2)$ can take many different shapes, ranging from analytic discs and sets of measure zero to the entire closed bidisc $\overline{\mathbb{D}}^2$ (see, for instance, \cite{C1988,BCG2024,BRK2022} and the references therein). In particular, $\sigma(\boldsymbol{V})$ can be a proper subset of $\overline{\mathbb{D}}^2$ of positive measure to which the bidisc dichotomy does not apply. A natural example arises in the class of commuting isometries satisfying $\operatorname{ran} V_1 \subseteq \operatorname{ran} V_2$, studied in \cite[Section~6.2]{BRK2022}, where $\sigma(\boldsymbol{V})$ is always contained in the closure of the Hartogs triangle
\begin{align*}
\triangle_H = \{(z_1, z_2) \in \mathbb{C}^2 : |z_1| < |z_2| < 1\},
\end{align*}
whereas the bidisc core operator $C(\boldsymbol{V})$ fails to be negative whenever $V_2$ is not unitary (see Remark \ref{1.5} for more details).

Motivated by these observations, we investigate a spectral dichotomy for commuting operator pairs with respect to the closed Hartogs triangle. A crucial feature of the bidisc in \cite{BCG2024} is that it contains the origin, and this fact is used at several key stages in their proofs. Since the origin does not belong to $\triangle_H$ (in fact, $(0,0) \in \partial \triangle_H$ is a singular boundary point) and $\triangle_H$ lacks the product symmetry of $\mathbb{D}^2$, the arguments in \cite{BCG2024} cannot be applied directly. Consequently, our analysis requires appropriately adapted arguments together with suitable alternative hypotheses in the present setting.

To investigate the spectral dichotomy for pairs of commuting isometries with respect to the closed Hartogs triangle, we first define the notion of the Hartogs triangle core operator, which plays a central role in our analysis.

\begin{definition}
    For a pair $\boldsymbol{T} = (T_1, T_2)$ of commuting bounded operators on a complex separable Hilbert space $\mathcal{H}$, the \textit{Hartogs triangle core operator} is defined by
    \begin{align*}
        H(\boldsymbol{T}) := T_2 T_2^* - T_1 T_1^* - T_2^2 T_2^{*2} + T_1 T_2 T_1^* T_2^*.
    \end{align*}
\end{definition}

Under suitable spectral hypotheses, $H(\boldsymbol{T}) \le 0$ forces the Harte spectrum of $\boldsymbol{T}$ into $\partial\triangle_H$. We then prove the dichotomies for the Taylor joint spectrum and for the essential and Weyl spectra of commuting isometries. More broadly, this approach links defining polynomials and hereditary inequalities to spectral localization, extending in Section~\ref{further-domains} to bounded Reinhardt domains in $\mathbb{C}^2$ (including generalized Hartogs triangles) and pointing towards two-dimensional monomial polyhedra \cite{BCEM2022}.
\begin{remark} \label{harbirela}
    Let $\boldsymbol{T}=(T_1, T_2)$ be a pair of commuting bounded linear operators on a Hilbert space $\mathcal H$ with $\sigma(\boldsymbol{T}) \subseteq \triangle_H.$ Then by the spectral projection property of the Taylor spectrum (see \cite[p.~25]{C1988}), $T_2$ is invertible. Therefore 
    \begin{align*}
        H(\boldsymbol{T})=T_2C(T_1T_2^{-1}, T_2)T_2^*.
    \end{align*}
    This shows that $H(\boldsymbol{T}) \geq 0$ (respectively, $\leq 0$) if and only if 
$C(T_1T_2^{-1}, T_2) \geq 0$ (respectively, $\leq 0$). Also, whenever $T_2$ is invertible, 
$H(T_1T_2, T_2) \geq 0$ (respectively, $\leq 0$) holds precisely when 
$C(T_1, T_2) \geq 0$ (respectively, $\leq 0$).
\end{remark}
 Let $\mathbb C, \mathbb D$ and $\mathbb T$ denote the complex plane, the open unit disc and the unit circle, respectively. We denote by $\mathcal B(\mathcal H)$ the Banach algebra of all bounded linear operators on a complex separable Hilbert space $\mathcal H$.
For an operator $T\in\mathcal B(\mathcal H)$, the symbols $\operatorname{ker}T$ and $\operatorname{ran}T$ represent the kernel and the range of $T$, respectively, while $T^*$ denotes the Hilbert space adjoint of $T$. By a commuting pair $\boldsymbol{T}=(T_1, T_2)$ on $\mathcal H$, we mean that $T_1,T_2 \in \mathcal{B}(\mathcal H)$ and $T_1T_2=T_2T_1.$ For a closed subspace $\mathcal M \subseteq \mathcal H,$ let $P_\mathcal M$ denote the orthogonal projection onto $\mathcal M.$ The joint kernel of $\boldsymbol{T}$ is defined by $\operatorname{ker}\boldsymbol{T}:=\operatorname{ker}T_1\cap \operatorname{ker}T_2.$ For a nonempty subset $\Omega\subseteq\mathbb C^2$, we write
$$
\Omega^*:=\left\{\bar {\boldsymbol{a}}=(\bar a_1, \bar a_2):
\boldsymbol{a}=(a_1, a_2)\in\Omega\right\},
$$
where $\bar w$ denotes the complex conjugate of $w \in \mathbb C$. For a nonempty subset $\Omega \subseteq \mathbb C^2,$ the symbols $\partial \Omega$, $\operatorname{int}(\Omega)$, and $\overline \Omega$
denote respectively the boundary of $\Omega$, the interior of $\Omega$, and the closure of $\Omega$. 

For the definitions and fundamental properties of various spectra, including the Taylor and Harte spectra, we refer the reader to \cite{C1988,H1988,T1970}. Throughout the paper, the notations
$$
\sigma(\boldsymbol{T}),\quad \sigma_H(\boldsymbol{T}),\quad \sigma_l(\boldsymbol{T}),\quad \sigma_r(\boldsymbol{T}),\quad
\sigma_{ap}(\boldsymbol{T}),\quad \sigma_e(\boldsymbol{T}),\quad \sigma_W(\boldsymbol{T})
$$
stand respectively for the Taylor spectrum, Harte spectrum, left spectrum, right spectrum, approximate point spectrum, Taylor essential spectrum and Taylor Weyl spectrum of $\boldsymbol{T}$.

We now state the main theorem of the paper concerning Taylor spectra of a commuting pair with negative Hartogs triangle core operator.
\begin{spdht} \label{dichotomy}
    Let $\boldsymbol{T}=(T_1, T_2)$ be a commuting pair on a Hilbert space $\mathcal H$  satisfying
    \begin{align} \label{Spectrum assumption}
        H(\boldsymbol{T}) \leq 0,\quad \sigma(\boldsymbol{T})\subseteq \overline {\triangle_H}, \mbox{ and }\sigma_l(T_2) \subseteq \mathbb T. 
    \end{align}
    Then either $\sigma(\boldsymbol{T}) =\overline{\triangle_H}$ or  $\sigma(\boldsymbol{T}) \subseteq \partial\triangle_H.$   
\end{spdht}
Unlike the isometric case, Theorem \ref{dichotomy} allows general commuting bounded pairs with $T_2$ neither invertible nor isometric. Thus, neither the factorization in Remark \ref{harbirela} nor Douglas's isometric factorization (see Remark \ref{1.5}) applies in general, making Theorem \ref{dichotomy} a direct extension beyond the framework of \cite{BCG2024}.

The following example illustrates that the assumption $  H(\boldsymbol{T}) \leq 0$ cannot be dropped in the above theorem.
\begin{example} \label{rangeinclunotsuff}
    Let $S=M_z$ be the unilateral shift on $H^2(\mathbb D)$, and let $(T_1,T_2)=(S^2,S)$. By the spectral mapping theorem (see \cite[Corollary~3.5]{C1988}),
\begin{align*}
\sigma(S^2,S)=\{(z^2,z):z\in\overline{\mathbb D}\}
\subseteq\overline{\triangle_H}.
\end{align*}
Furthermore, $\sigma_l(S)\subseteq\mathbb T$. For $0<|z|<1$ we have $|z^2|<|z|<1$. Thus $\sigma(S^2,S)$ is not contained in $\partial{\triangle_H}$. On the other hand, $(0, 3/4) \in \triangle_H\setminus \sigma(S^2,S)$, this shows that the spectrum is a proper subset of $\overline{\triangle_H}$.
Note that  $\langle H(S^2,S)z,z\rangle=1>0$, and hence the negativity assumption fails.
\end{example}
It is well known that for an isometry $V,$ $\sigma(V) \subseteq \overline{\mathbb D}$ and $\sigma_l(V)\subseteq \mathbb T.$ (see \cite[Theorem~1.1]{AS1995}). Now an application of the spectral mapping theorem along with Theorem \ref{dichotomy} yields the following.
\begin{SDCI} \label{spectrum property}
     Let $\boldsymbol{V}=(V_1, V_2)$ be a pair of commuting isometries on a Hilbert space $\mathcal H$ such that $H(\boldsymbol{V}) \leq 0.$ Then either $\sigma(\boldsymbol{V}) =\overline{\triangle_H}$ ~or~ $\sigma(\boldsymbol{V}) \subseteq \partial\triangle_H.$ 
\end{SDCI}
\begin{remark} \label{1.5}
The negativity condition $H(\boldsymbol{V}) \le 0$ identifies a natural class of commuting operator pairs and refines the range-inclusion theory of \cite[Section~6]{BRK2022}. For a commuting pair of isometries $\boldsymbol{V} = (V_1, V_2)$, the inequality $H(\boldsymbol{V}) \le 0$ forces $\operatorname{ker} V_2^* \subseteq \operatorname{ker} V_1^*$, or equivalently $\operatorname{ran} V_1 \subseteq \operatorname{ran} V_2$ (see the proof of Proposition~\ref{spectrum property}). By Douglas's range inclusion theorem (see \cite{D1966}), we may write $V_1 = V_2 V_3$ for the unique commuting isometry $V_3 = V_2^* V_1$, which gives
\begin{align*}
    H(\boldsymbol{V}) = V_2 C(V_3, V_2) V_2^* \qquad \text{and} \qquad C(V_3, V_2) = V_2^* H(\boldsymbol{V}) V_2.
\end{align*}
Hence $H(\boldsymbol{V}) \le 0$ holds if and only if $\operatorname{ran} V_1 \subseteq \operatorname{ran} V_2$ and $C(V_3, V_2) \le 0$. In view of \cite[Lemma~4.6 and Theorem~4.11]{BRK2022}, this means precisely that $(V_3, V_2)$ is unitarily equivalent to the orthogonal direct sum of a modified bi-shift and a zero-defect pair, connecting our setting with the negative bidisc core theory of \cite{BCG2024}.

However, the bidisc dichotomy of \cite{BCG2024} does not apply directly to $\boldsymbol{V}$ whenever $V_2$ is not unitary. Indeed, $\operatorname{ker} V_2^* \subseteq \operatorname{ker} V_1^*$ is then non-trivial, and any unit vector $x \in \operatorname{ker} V_2^*$ satisfies $V_1^* x = V_2^* x = 0$, so that
\begin{align*}
    \langle C(\boldsymbol{V})x, x \rangle = \|x\|^2 - \|V_1^* x\|^2 - \|V_2^* x\|^2 + \|V_1^* V_2^* x\|^2 = 1 > 0.
\end{align*}
Thus $C(\boldsymbol{V})$ is never negative and is in fact indefinite, consistent with \cite[Table~1]{BRK2022} (for instance, $H(S, S) = 0$ whereas $C(S, S)$ is indefinite, where $S$ is as in Example~\ref{rangeinclunotsuff}). Moreover, range inclusion alone ensures only the containment $\sigma(\boldsymbol{V}) \subseteq \overline{\triangle_H}$ \cite[Lemma~6.11]{BRK2022}, and not the dichotomy (see Example~\ref{rangeinclunotsuff}). Proposition~\ref{spectrum property} and Section~3 supply this additional spectral rigidity for $\sigma(\boldsymbol{V})$, $\sigma_e(\boldsymbol{V})$ and $\sigma_W(\boldsymbol{V})$.
\end{remark}
The outline of the paper is as follows. In Section \ref{S2}, we present the proof of Theorem \ref{dichotomy} and Proposition \ref{spectrum property}. To achieve this, we prove a topological fact and localization of the Harte spectrum via negative core operator (see Lemmas \ref{Topological} and \ref{Harte spectrum}). We also
give sufficient conditions for the Taylor and Harte spectra to be contained in topological boundary of Hartogs triangle. In Section \ref{S3}, we prove spectral dichotomy for Taylor essential spectrum and Taylor Weyl spectrum (see Propositions \ref{essentialspectra} and \ref{Weylspec}). In Section \ref{S4}, we provide an example demonstrating the results obtained in this note. We conclude the paper by exhibiting a class of domains on which spectral dichotomy can be established under certain conditions.
\section{proof of Theorem \ref{dichotomy} and applications} \label{S2}
The following topological fact was proved in \cite[Lemma~2.1]{BCG2024}. We include it here for the reader’s convenience and provide an alternative proof for completeness.
\begin{lemma} \label{Topological}
  Let $\Omega$ be a nonempty open connected subset of $\mathbb C^2.$ If $A$ is a closed subset of $\overline{\Omega}$ and $\partial A\subseteq \partial \Omega.$ Then either $A=\overline{\Omega}$ or $A \subseteq \partial\Omega.$  
\end{lemma}
\begin{proof}
Let $
B=A\cap \Omega .
$
Hence the set $B$ is closed in $\Omega$. We now show that $B$ is also open in $\Omega$. If $B=\emptyset,$ then nothing to prove. Therefore, assume that $B\neq \emptyset.$ Let $x\in B$. Since $x\in \Omega$ and $\Omega$ is open, there exists
$r>0$ such that $
\mathbb B(x,r)\subseteq \Omega .
$ Suppose that every neighborhood of $x$ meets $\Omega\setminus A$.
Then $x\in \partial A$. By hypothesis,
$
\partial A\subseteq \partial \Omega .
$
But $x\in \Omega$, whereas $
\partial \Omega \cap \Omega=\emptyset,
$
a contradiction. Therefore there exists $\varepsilon>0$ such that $
\mathbb B(x,\varepsilon)\subseteq B.
$
Hence, $B$ is open in $\Omega$. Since $B$ is both open and closed in the connected set $\Omega$, $B=\Omega .$ Then $
\Omega\subseteq A\subseteq \overline{\Omega}.
$
It follows that $
A=\overline{\Omega}.
$
\end{proof}
Recall that 
\begin{align*}
    \sigma_H(\boldsymbol{T})
=\sigma_l(\boldsymbol{T})\cup\sigma_r(\boldsymbol{T}), \quad
\sigma_l(\boldsymbol{T})=\sigma_{ap}(\boldsymbol{T}), \quad
\sigma_r(\boldsymbol{T}^*)=\sigma_l(\boldsymbol{T})^*,
\end{align*}
where $\boldsymbol{T}^*=(T_1^*,T_2^*)$ (see \cite{C1988}). The following result concerns the Harte spectrum of $\boldsymbol{T}$.
\begin{lemma} \label{Harte spectrum}
    Let $\boldsymbol{T}=(T_1, T_2)$ be a commuting pair on a Hilbert space $\mathcal H$ satisfying \eqref{Spectrum assumption}.
    Then $\sigma_H(\boldsymbol{T})$ is contained in $\partial\triangle_H.$
\end{lemma}
\begin{proof}
  Let $(z_1, z_2) \in \sigma_r(\boldsymbol{T}).$ Then $(\bar{z}_1,\bar{z}_2) \in \sigma_l(\boldsymbol{T}^*)=\sigma_{ap}(\boldsymbol{T}^*)$. Hence, there exists a sequence $\{x_n\}_{n \in \mathbb N}$ of unit vectors in $\mathcal H$ such that $$\|T_1^*x_n-\bar z_1x_n\| \rightarrow 0 \mbox{ and }\|T_2^*x_n-\bar z_2x_n\| \rightarrow 0 \text{ as } n \rightarrow \infty.$$ Since $H(\boldsymbol{T})\leq 0,$
  \begin{align*}
      &(|z_2|^2-|z_1|^2)(1-|z_2|^2)\\&=\lim_{n \rightarrow \infty}\Big[\|T_2^*x_n\|^2-\|T_1^*x_n\|^2-\|T_2^{*2}x_n\|^2+\|T_1^*T_2^*x_n\|^2\Big] \leq 0.
  \end{align*}
Combining this with the assumption that $\sigma(\boldsymbol{T})\subseteq \overline {\triangle_H},$ we have $(|z_2|^2-|z_1|^2)(1-|z_2|^2)=0.$ This yields that $\sigma_r(T_1, T_2)\subseteq \partial\triangle_H.$ On the other hand, $\sigma_l(\boldsymbol{T})\subseteq\overline{\mathbb D} \times \mathbb T\subseteq\partial\triangle_H$ (see \cite[p.~25]{C1988}). This completes the proof.
\end{proof}
We now present the proof of Theorem \ref{dichotomy}.
\begin{proof}[Proof of Theorem \ref{dichotomy}]
    By a theorem of Ch\={o} and Takaguchi (see \cite{CT1981} and \cite[Theorem~6.8]{C1988}), we have $\partial\sigma(\boldsymbol{T})\subseteq \partial \sigma_H(\boldsymbol{T}).$ This combined with Lemmas \ref{Topological} and \ref{Harte spectrum}, we have the conclusion.
\end{proof}
Note that for a pair $\boldsymbol{V}=(V_1, V_2)$ of commuting isometries on a Hilbert space $\mathcal H$, $H(\boldsymbol{V})=0$ on $V_1V_2^2\mathcal H.$ Now an application of Theorem \ref{dichotomy} and Douglas's range inclusion theorem (see \cite{D1966}) yields Proposition \ref{spectrum property}.
\begin{proof}[Proof of Proposition \ref{spectrum property}]
     Assume that  $H(\boldsymbol{V}) \leq 0.$ It suffices to check the behavior of $H(\boldsymbol{V})$ on $\operatorname{ker}V_1^*V_2^{*2}.$ It is easy to see that 
    \beqn
\operatorname{ker}V_1^*V_2^{*2}=\operatorname{ker}V_2^{*} \oplus V_2(\operatorname{ker}V_2^{*})\oplus V_2^2(\operatorname{ker}V_1^*).
    \eeqn
For $x \in \operatorname{ker}V_2^{*},$ it follows that
\beqn
\langle H(\boldsymbol{V})V_2x, V_2x \rangle = \|x\|^2 -\|V_1^*V_2x\|^2+\|V_1^*x\|^2.
\eeqn
Since $H(\boldsymbol{V}) \leq 0,$ we have $V_1^*x=0.$ Hence, $\operatorname{ker}V_2^{*} \subseteq \operatorname{ker}V_1^{*}.$ As an isometry has a closed range, it implies that $\operatorname{ran}V_1 \subseteq \operatorname{ran}V_2.$ For any $h \in \mathcal{H},$ there exists a unique $h' \in \mathcal{H}$ such that $V_1h=V_2h'.$ Define an operator $V_3 : \mathcal{H} \rightarrow \mathcal{H}$ such that $V_3h=h'.$ It is now easy to see that $V_3$ is linear and $V_1=V_2V_3.$ Note that $$\|V_3h\| = \|h'\| = \|V_2h'\| = \|V_1h\| = \|h\|.$$ Hence, $V_3$ is bounded and, in fact, an isometry. Now, $$V_3V_2=V_2^*V_1V_2=V_1=V_2V_3.$$ Thus, $V_3$ commutes with $V_2.$ Thus $\boldsymbol{V}=(V_2V_3, V_2).$ Now an application of spectral mapping theorem for Taylor spectrum yields that $(V_1, V_2)$ satisfies \eqref{Spectrum assumption}. Now an application of Theorem \ref{dichotomy} completes the proof.
\end{proof}
\begin{remark} \label{illustraingexample}
 The conclusion of Proposition \ref{spectrum property} does not hold if we drop the assumption $H(\boldsymbol{V}) \leq 0.$ To demonstrate this, consider the commuting isometric pair $(M_{z_1}, M_{z_2})$ on the Hardy space $H^2(\mathbb{D}^2).$ Since \begin{align*}
       H(M_{z_1}, M_{z_2})=P_{M_{z_2}(\operatorname{ker}M_{z_2}^*)}-P_{M_{z_1}(\operatorname{ker}M_{z_2}^*)}
   \end{align*}
and the closed subspaces $M_{z_1}(\operatorname{ker}M_{z_2}^*)$ and $M_{z_2}(\operatorname{ker}M_{z_2}^*)$ are both infinite-dimensional and share no common vectors other than the zero vector, it follows that the Hartogs triangle core operator $H(M_{z_1}, M_{z_2})$ is indefinite. Furthermore, the Taylor spectrum $\sigma(M_{z_1}, M_{z_2}) = \overline{\mathbb{D}}^2$, which properly contains $\overline{\triangle_H}$. Additionally, the converse of Proposition \ref{spectrum property} does not hold. For instance, one can consider the pair $(\mathscr{M}_{z_1}, \mathscr{M}_{z_2})$ on the Hardy space $H^2(\triangle_H)$ of the Hartogs triangle, where $\mathscr{M}_{z_1}$ and $\mathscr{M}_{z_2}$ denote the operator of multiplication by $z_1$ and $z_2,$ respectively (see Section \ref{S4}). For this pair, $\sigma (\mathscr{M}_{z_1}, \mathscr{M}_{z_2})=\overline{\triangle_H}$ and $H(\mathscr{M}_{z_1}, \mathscr{M}_{z_2})\gneq 0.$ 
\end{remark}
Let $\Omega \subseteq \mathbb C^2$ be a nonempty bounded subset. Let $\mathcal A_{\overline{ \Omega}}$ denote the subalgebra of all functions
continuous on $\overline{ \Omega}$ and holomorphic in an open neighborhood of $\overline{ \Omega}$. The Shilov boundary $S_0(\overline\Omega,\mathcal A_{\overline{ \Omega}})$ is the smallest closed subset
$F$ of $\overline\Omega$ such that
$$
\sup_F|f|=\sup_{\overline\Omega}|f|
\qquad \text{for every } f\in \mathcal A_{\overline{ \Omega}}.
$$
For $f \in \mathcal A_{\overline{ \Omega}},$ let $V_f=\{z\in \overline{ \Omega}:\ f(z)=0\}.$ Recall from \cite[p. 71]{M1993} that the first ordered Shilov boundary is defined as
\begin{align} \label{firstordershilov}
  S_1(\overline{ \Omega},\mathcal A_{\overline{ \Omega}})
=
\overline{
\bigcup_{f\in\mathcal A_{\overline{ \Omega}}}
S_0(V_f,\mathcal A_{\overline{ \Omega}}|_{V_f})
}.  
\end{align}
\begin{corollary} \label{Harteequalbd}
    Let $\boldsymbol{T}=(T_1, T_2)$ be a commuting pair on a Hilbert space $\mathcal H$ satisfying \eqref{Spectrum assumption} and $(0,1/2) \in \sigma(\boldsymbol{T})$. Then $\sigma_H(\boldsymbol{T})=\partial\triangle_H.$
\end{corollary}
\begin{proof}
Since $(0,1/2) \in \sigma(\boldsymbol{T}),$ by Theorem \ref{dichotomy}, we have $\sigma(\boldsymbol{T})= \overline{ \triangle_H}.$ Further, from Lemma \ref{Harte spectrum}, we have $\sigma_H(\boldsymbol{T})\subseteq \partial\triangle_H.$ For the reverse inclusion, We first show that $$\partial \triangle_H\subseteq S_1(\overline{ \triangle_H}, \mathcal A_{\overline{ \triangle_H}})
,$$
where
$$
\partial \triangle_H=
\{(z,w)\in \overline{ \triangle_H}:\ |w|=1\}
\cup
\{(z,w)\in \overline{ \triangle_H}:\ |z|=|w|\}.
$$
We divide the proof into three cases.

\noindent
{\bf Case 1:} Let $(\alpha,\beta)\in \overline{ \triangle_H}$ with $|\beta|=1$.

Consider $
f(z,w)=z-\frac{\alpha}{\beta}w.
$
Then 
$$
V_f
=
\left\{
\left(\frac{\alpha}{\beta}t,t\right): |t|\le1
\right\}.
$$
Hence $V_f$ is an analytic disc parametrized by $t\mapsto \left(\frac{\alpha}{\beta}t,t\right).$ The algebra $\mathcal A_{\overline{ \triangle_H}}|_{V_f}$ can be identified with the disc algebra
$\mathcal A_{\overline{\mathbb D}}$.
Therefore
$$
S_0(V_f,\mathcal A_{ \overline{ \triangle_H}}|_{V_f})
=
\left\{
\left(\frac{\alpha}{\beta}t,t\right): |t|=1
\right\}.
$$

Since $(\alpha,\beta)$ corresponds to $t=\beta$ and $|\beta|=1$, $(\alpha,\beta) \in S_0(V_f,\mathcal A_{\overline{ \triangle_H}}|_{V_f}).$ This combined with \eqref{firstordershilov} yields that $
(\alpha,\beta)\in S_1(\overline{ \triangle_H},\mathcal A_{\overline{ \triangle_H}}).
$

\medskip

\noindent
{\bf Case 2:} Let $(\alpha,\beta)\in \overline{ \triangle_H}$ satisfy $0<|\alpha|=|\beta|<1.$

 Consider $f(z,w)=z-\alpha.$ Then $V_f=\{(\alpha,w): |\alpha|\le |w|\le1\}.$
The Shilov boundary of $V_f$ is 
$$
S_0(V_f,\mathcal A_{ \overline{ \triangle_H}}|_{V_f})
=
\{(\alpha,w): |w|=|\alpha|\}
\cup
\{(\alpha,w): |w|=1\}.
$$
Since $|\beta|=|\alpha|$, $(\alpha,\beta) \in S_0(V_f,\mathcal A_{\overline{ \triangle_H}}|_{V_f}).$ It now follows from \eqref{firstordershilov} that $(\alpha,\beta)\in S_1(\overline{ \triangle_H},\mathcal A_{\overline{ \triangle_H}}).$

\medskip

\noindent
{\bf Case 3:} $(\alpha, \beta)=(0,0)$.

Take $f(z,w)=w.$ Then $V_f=\{(0,0)\}.$
Therefore $(0,0)\in S_1(\overline{ \triangle_H},\mathcal A_{\overline{ \triangle_H}}).$
Combining cases $1,2$ and $3,$ we have
$$
\partial\triangle_H\subseteq S_1(\overline{ \triangle_H},\mathcal A_{\overline{\triangle_H}}).
$$
This combined with \cite[Corollary 3]{M1993} yields that $\partial\triangle_H \subseteq \sigma_H(\boldsymbol{T}).$
This completes the proof.
\end{proof}
From the proof of last result, it also follows that $$S_1(\overline{ \triangle_H},\mathcal A_{\overline{\triangle_H}})=\partial\triangle_H.$$
We conclude this section with a consequence of Proposition \ref{spectrum property}, which describes the location of the spectrum when $H(\boldsymbol{V}) = 0$.
\begin{corollary} \label{specbdequal}
    Let $\boldsymbol{V}=(V_1, V_2)$ be a pair of commuting isometries on a Hilbert space $\mathcal H$ such that $H(\boldsymbol{V}) = 0.$ Then $\sigma(\boldsymbol{V}) \subseteq \partial\triangle_H.$ 
\end{corollary}
\begin{proof}
Since $H(\boldsymbol{V}) = 0,$ it follows from the proof of Proposition \ref{spectrum property} that there exists an isometry $V_3$ such that $\boldsymbol{V}=(V_2V_3, V_2).$ It now follows from observation $V_2^*H(\boldsymbol{V})V_2=C(V_3,V_2)$ and assumption $H(\boldsymbol{V})=0$ that $C(V_3,V_2)=0.$ Now an application of \cite[Corollary~2.4]{BCG2024} and spectral mapping property completes the proof.
\end{proof}

\section{Spectral dichotomy-essential and Weyl spectrum} \label{S3}
In this section, we discuss several applications of the Proposition \ref{spectrum property} to other spectra. We begin by recalling several properties of the various spectra that will be used throughout this section. Whenever $\boldsymbol{a}=(a_1,a_2)\notin\sigma_e(T)$, the Fredholm index of $\boldsymbol{T}-\boldsymbol{a}$ is defined by
\begin{equation} \label{Indexformula}
\operatorname{ind}(\boldsymbol{T}-\boldsymbol{a}):=
\sum_{k=0}^{2}(-1)^k\dim H^k(\boldsymbol{T}-\boldsymbol{a}),
\end{equation}
where $H^k(\boldsymbol{T})$ denotes the $k$-th cohomology group of the Koszul complex $K(\boldsymbol{T},\mathcal H)$, and $\dim$ denotes the Hilbert space dimension.

We shall frequently use the following well-known relations (see \cite{C1988,H1988}):
\begin{align} \label{manyspectrumprop}
&H^0(\boldsymbol{T}-\boldsymbol{a})
\cong \operatorname{ker}(\boldsymbol{T}-\boldsymbol{a}), \quad
H^2(\boldsymbol{T}-\boldsymbol{a})
\cong \operatorname{ker}(\boldsymbol{T^*}-\overline {\boldsymbol{a}}),
\quad \boldsymbol{a}\notin\sigma_e(\boldsymbol{T}).
\end{align}
Here $\cong$ denotes Hilbert space isomorphism.

The following result concerns the essential spectrum. The proof strategy is adapted from \cite[Proposition~10.6]{AS1996}.
\begin{proposition} \label{essentialspectra}
    Let $\boldsymbol{V}=(V_1, V_2)$ be a pair of commuting isometries on a Hilbert space $\mathcal H$ satisfying $H(\boldsymbol{V})\leq0.$ Then either $\sigma_e(\boldsymbol{V}) \subseteq \partial\triangle_H $ or $\sigma_e(\boldsymbol{V})=\overline{\triangle_H}.$
\end{proposition}
\begin{proof}
  Let $\mathcal{K}(\mathcal{H})$ denote the collection of compact operators in $\mathcal{B}(\mathcal{H})$. Then $\mathcal{K}(\mathcal{H})$ is a norm-closed ideal in $\mathcal{B}(\mathcal{H})$, and the quotient $\mathcal{B}(\mathcal{H})/\mathcal{K}(\mathcal{H})$ is a unital $C^*$-algebra. The canonical map
$$
\pi_0 : \mathcal{B}(\mathcal{H}) \to \mathcal{B}(\mathcal{H})/\mathcal{K}(\mathcal{H})
$$
is a unital $*$-representation. Since $\mathcal{B}(\mathcal{H})/\mathcal{K}(\mathcal{H})$ is a unital $C^*$-algebra, there exist a Hilbert space $\mathcal{M}$ and an injective unital $*$-representation
$$
\pi : \mathcal{B}(\mathcal{H})/\mathcal{K}(\mathcal{H}) \to \mathcal{B}(\mathcal{M})
$$
(see \cite[Theorem~VIII.5.17]{C1997}). Consider the pair \begin{align} \label{tildeV}
  \tilde {\boldsymbol{V}}=(\tilde V_1, \tilde V_2):=(\pi\circ \pi_0(V_1), \pi\circ \pi_0(V_2)).  
\end{align} Since $\pi\circ \pi_0$ is a unital $*$-representation, $(\tilde V_1, \tilde V_2)$ is a pair of commuting isometries. 
\begin{align*}
H(\tilde {\boldsymbol{V}})
&=
\pi(\pi_0(V_2))\pi(\pi_0(V_2))^*-\pi(\pi_0(V_1))\pi(\pi_0(V_1))^*
\\
&-\pi(\pi_0(V_2))^2\pi(\pi_0(V_2))^{*2} 
+\pi(\pi_0(V_1))\pi(\pi_0(V_2))
\pi(\pi_0(V_1))^*\pi(\pi_0(V_2))^*.
\end{align*}
Since $\pi$ is a $*$-representation,
\begin{align*}
H(\tilde V_1, \tilde V_2)
=
\pi\!\left(
\pi_0\!\left(
V_2V_2^*-V_1V_1^*-V_2^2V_2^{*2}
+V_1V_2V_1^*V_2^*
\right)
\right).
\end{align*}
Therefore, $H(\tilde {\boldsymbol{V}})
=
\pi(\pi_0(H(\boldsymbol{V}))).$ Since $H(\boldsymbol{V})\le 0$, $H(\tilde {\boldsymbol{V}})\leq 0.$ Now an application of Proposition \ref{spectrum property} together with the fact that $\sigma(\tilde {\boldsymbol{V}})=\sigma_e(\boldsymbol{V})$ completes the proof (see \cite[Theorem~2]{C1981}).
\end{proof}
\begin{remark}
    Let $\boldsymbol{V}=(V_1, V_2)$ be a pair of commuting isometries such that $H(\boldsymbol{V})$ is a compact operator. Then $H(\tilde {\boldsymbol{V}})=0$ (see \eqref{tildeV}). Now from the proof of Proposition \ref{spectrum property}, it follows that there exists an isometry $V_3$ such that $\tilde V_1=\tilde V_2V_3$ and $C(\tilde V_2^*\tilde V_1,\tilde V_2)=0.$ Now it follows from \cite[Theorem~3.4]{HQY2015} that $\tilde V_2^*\tilde V_1\tilde V_2^*=\tilde V_2^{*2}\tilde V_1.$ Equivalently, the operator $V_2^*V_1V_2^*-V_2^{*2}V_1$ is compact.
\end{remark}
Note that $(0,0)$ does not belong to the domain $\triangle_H,$ rather $(0,0)\in \partial\triangle_H.$ The following result concerns when essential spectrum is contained or equal to $\partial\triangle_H.$
\begin{corollary} \label{essentialspectracoro}
    Let $\boldsymbol{V}=(V_1, V_2)$ be a pair of commuting isometries on a Hilbert space $\mathcal H$ such that $H(\boldsymbol{V})\leq 0.$ Then the following holds:
    \begin{enumerate}
        \item[$\mathrm{(i)}$] If $(0,s)\notin \sigma_e(\boldsymbol{V})$ for some $0<|s|<1,$ then $ \sigma_e(\boldsymbol{V}) \subseteq\partial\triangle_H.$
        \item[$\mathrm{(ii)}$] If $(0,s)\notin \sigma_e(\boldsymbol{V})$ and $(0,s)\in \sigma(\boldsymbol{V})$ for some $0<|s|<1$, then $ \sigma_e(\boldsymbol{V}) =\partial\triangle_H.$
    \end{enumerate}
\end{corollary}
\begin{proof}
    $\mathrm{(i):}$ Assume that $(0,s)\notin \sigma_e(\boldsymbol{V})$ for some $0<|s|<1.$ Then, by Proposition \ref{essentialspectra}, we have (i). To see $\mathrm{(ii)},$ assume that $(0,s)\notin \sigma_e(\boldsymbol{V})$ and $(0,s)\in \sigma(\boldsymbol{V})$ for some $0<|s|<1.$ An application of Proposition \ref{spectrum property} yields that $\sigma(\boldsymbol{V})=\overline{\triangle_H}.$ 
     It is easy to see that joint kernel of $(V_1, V_2-s)$ is trivial. Let $x \in \operatorname{ker}V_1^* \cap \operatorname{ker}(V_2^*-\bar sI).$ Then \begin{align*}
        V_1^*x=0, \quad V_2^*x=\bar sx.
    \end{align*}
    This yields that
    \begin{align*}
        \langle H(V_1, V_2)x,x\rangle=\langle V_2V_2^*x,x \rangle -\langle V_2^2V_2^{*2}x,x \rangle=\left[|s|^2-|s|^4\right]\|x\|^2 
    \end{align*}
 This combined with the assumption $H(\boldsymbol{V})\leq 0$ yields that $x=0.$ Since $(0,s)\notin \sigma_e(\boldsymbol{V})$ and $(0,s)\in \sigma(\boldsymbol{V})$ for some $0<|s|<1$, we have $\operatorname{ind}(V_1, V_2-s)\neq 0$ (see \eqref{Indexformula} and \eqref{manyspectrumprop}).
    This combined with the continuity of Fredholm index 
    (see \cite[Theorem~3]{C1981}) shows that $\boldsymbol{a}\rightarrow \operatorname{ind}(\boldsymbol{V}-\boldsymbol{a}) $ is nonzero on the connected component of $\mathbb C^2\setminus \sigma_e(\boldsymbol{V})$ containing $(0,s).$ Since $\sigma(\boldsymbol{V})=\overline{\triangle_H},$ $\operatorname{ind}(\boldsymbol{V}-\boldsymbol{a})=0$ for any $\boldsymbol{a} \in \mathbb C^2\setminus \overline{\triangle_H}$ and hence $\mathbb C^2\setminus \sigma_e(\boldsymbol{V})$ is not connected. This combined with $ \sigma_e(\boldsymbol{V}) \subseteq\partial\triangle_H$ yields that $ \sigma_e(\boldsymbol{V}) =\partial\triangle_H.$
\end{proof}
The conclusion in Corollary \ref{essentialspectracoro}(i) remains valid if the condition
$H(\boldsymbol{V})\leq 0$ is replaced by the assumption that
$H(\boldsymbol{V})$ is compact.
\begin{corollary} \label{compactessen}
    Let $\boldsymbol{V}$ be a pair of commuting isometries such that $H(\boldsymbol{V})$ is a compact operator. Then $ \sigma_e(\boldsymbol{V}) \subseteq\partial\triangle_H.$
\end{corollary}
\begin{proof}
  Assume that $H(\boldsymbol{V})$ is a compact operator. We have $H(\tilde {\boldsymbol{V}})=0,$ where $\tilde {\boldsymbol{V}}$ as defined in \eqref{tildeV}. Now an application of Corollary \ref{specbdequal} yields that $\sigma(\tilde {\boldsymbol{V}})\subseteq \partial \triangle_H.$ Now an application of \cite[Theorem~2]{C1981} completes the proof. 
\end{proof}
Recall that the Taylor Weyl spectrum is given by 
\begin{align*}
    \sigma_W(\boldsymbol{V})=\sigma_e(\boldsymbol{V})\cup \{\boldsymbol{a} \in \sigma(\boldsymbol{V})\setminus \sigma_e(\boldsymbol{V}):\operatorname{ind}(\boldsymbol{V}-\boldsymbol{a})\neq 0\}
\end{align*}
We now prove the spectral dichotomy of the Taylor Weyl spectrum via the Hartogs triangle core operator.
\begin{proposition} \label{Weylspec}
 Let $\boldsymbol{V}=(V_1, V_2)$ be a pair of commuting isometries on a Hilbert space $\mathcal H$ satisfying $H(\boldsymbol{V})\leq0.$ Then either $\sigma_W(\boldsymbol{V}) \subseteq \partial\triangle_H $ or $\sigma_W(\boldsymbol{V})=\overline{\triangle_H}.$
 \end{proposition}
 \begin{proof}
Since $H(\boldsymbol{V})\leq 0$, Proposition \ref{spectrum property} implies that either
$\sigma(\boldsymbol{V})\subseteq \partial\triangle_H$ or
$\sigma(\boldsymbol{V})=\overline{\triangle_H}$. First, assume that $\sigma(\boldsymbol{V})\subseteq \partial\triangle_H$.
Since $\sigma_W(\boldsymbol{V})\subseteq \sigma(\boldsymbol{V})$, it follows immediately that
$\sigma_W(\boldsymbol{V})\subseteq \partial\triangle_H$.

Now suppose that $\sigma(\boldsymbol{V})=\overline{\triangle_H}$.
If $(0,s)\in \sigma_e(\boldsymbol{V})$ for some $0<|s|<1$, then Proposition
\ref{essentialspectra} yields that
$\sigma_e(\boldsymbol{V})=\overline{\triangle_H}$.
Consequently, $\sigma_W(\boldsymbol{V})=\overline{\triangle_H}$. Therefore, assume that $(0,s)\notin \sigma_e(\boldsymbol{V})$ for some
$0<|s|<1$. By Corollary \ref{essentialspectracoro}(ii), we have 
$\sigma_e(\boldsymbol{V})=\partial\triangle_H$.
Moreover, the proof of Corollary \ref{essentialspectracoro} shows that
\begin{align*}
    \operatorname{ind}(\boldsymbol{V}-\boldsymbol{a})\neq 0,
    \quad \boldsymbol{a}\in \triangle_H.
\end{align*}
Hence,
$\triangle_H\subseteq \sigma_W(\boldsymbol{V})$.
Since $\sigma_W(\boldsymbol{V})\subseteq \overline{\triangle_H}$ and
$\partial\triangle_H\subseteq \sigma_W(\boldsymbol{V})$, we conclude that
$\sigma_W(\boldsymbol{V})=\overline{\triangle_H}$.
This completes the proof.
 \end{proof}
\section{An Example} \label{S4}
In this section, we consider an example with negative Hartogs triangle core operator. We describe its spectral picture via the results obtained in this note. Recall from \cite[Section~7]{CJP2023} (see also \cite[Section~3]{M2021}) that the Hardy space $H^2(\triangle_H)$ of $\triangle_H$ is defined as 
\begin{equation*}
\left\{ f\in \mathrm{Hol}(\triangle_H):\sup_{0<s,t<1}\int_0^{2\pi}\int_0^{2\pi}|f(ste^{i\theta_1},te^{i\theta_2})|^2 st^2 d\theta_1 d\theta_2<\infty\right\},
\end{equation*}
with the norm
\begin{align*}
    \|f\|^2&:=\sup_{0<s,t<1}\frac{1}{4\pi^2}\int_0^{2\pi}\int_0^{2\pi}|f(ste^{i\theta_1},te^{i\theta_2})|^2 st^2 d\theta_1 d\theta_2\\
    &=\sum_{j=0}^\infty \sum_{k=-j-1}^\infty |\hat{f}(j,k)|^2,
\end{align*}
where $\hat{f}(j,k)$ denote the Fourier coefficient of $f$ for $j,k \in \mathbb Z.$ Denote $e_{\alpha}:=\frac{1}{z_2}\left(\frac{z_1}{z_2}\right)^{\alpha_1}z_2^{\alpha_2}$ for any $\alpha=(\alpha_1, \alpha_2)\in \mathbb Z^2.$ It is easy to see that $\{e_\alpha: \alpha\geq0\}$ is an orthonormal basis of $H^2(\triangle_H)$ (see \cite[p.~4]{JP2025}). For $j=1,2,$ let $\mathscr M_{z_j}$ denote the operator of multiplication by the coordinate function $z_j$ in $H^2(\triangle_H).$ Define a linear operator $J$ on $H^2(\triangle_H)$ by 
\begin{align*}
 J(e_\alpha):=\begin{cases}
     e_{\alpha+2\varepsilon_1} &\mbox{ if }\alpha_1\geq \alpha_2,\\e_{\alpha+\varepsilon_1-\varepsilon_2} &\mbox{ if }\alpha_1+1=\alpha_2\\e_{\alpha-2\varepsilon_2} &\mbox{ if }\alpha_1+2\leq \alpha_2,    
 \end{cases}
\end{align*}
where $\varepsilon_1=(1,0)$ and $\varepsilon_2=(0,1).$
It is straightforward to verify that $J$ is an isometry on
$\operatorname{span}\{e_\alpha : \alpha \geq 0\},$ and hence it extends to a unitary operator on $H^2(\triangle_H)$.
Consider the operators $K_1$ and $K_2$ on $H^2(\triangle_H)$ (cf. \cite[Subsection~4.1]{BRK2022}) defined as 
\begin{align} \label{K1K2}
    K_1:=\mathscr{M}_{z_1} \mbox{ and } K_2:=\mathscr{M}_{z_2}J.
\end{align}
\begin{remark}
    The operators $K_1$ and $K_2$ are commuting isometries. Indeed, $K_1K_2=\mathscr{M}_{z_1}\mathscr{M}_{z_2}J=\mathscr{M}_{z_2}\mathscr{M}_{z_1}J=\mathscr{M}_{z_2}J\mathscr{M}_{z_1},$ the last equality follows from the observation that $J\mathscr{M}_{z_1}=\mathscr{M}_{z_1}J.$
\end{remark}
\begin{lemma} \label{actionk1k2}
    For the commuting pair $(K_1, K_2)$ as defined in \eqref{K1K2}, $$H(K_1, K_2)\leq 0.$$
\end{lemma}
\begin{proof}
It is easy to see that \begin{align*}
    H(K_1, K_2)&=K_2K_2^*-K_1K_1^*-K_2^2K_2^{*2}+K_1K_2K_1^*K_2^*\\&=P_{K_2(\operatorname{ker}K_2^*)}-P_{K_1(\operatorname{ker}K_2^*)}.
\end{align*}
Since $\operatorname{ker}(K_2^*)=\overline{\operatorname{span}}\{e_\alpha: \alpha_2=0\},$
\begin{align*}
    &K_2(\operatorname{ker}K_2^*)=\overline{\operatorname{span}}\{e_{\alpha+2\varepsilon_1+\varepsilon_2}: \alpha_2=0\} \mbox { and } \\&K_1(\operatorname{ker}K_2^*)=\overline{\operatorname{span}}\{e_{\alpha+\varepsilon_1+\varepsilon_2}: \alpha_2=0\}
\end{align*}
(see \cite[p.~17]{CJP2023}). Thus, $H(K_1, K_2)$ is negative of orthogonal projection onto the space spanned by $e_{\varepsilon_1+\varepsilon_2}.$
\end{proof}
\begin{proposition}
    Let $(K_1, K_2)$ be an isometric pair as defined in \eqref{K1K2}. Then
    \begin{enumerate}
        \item[$\mathrm{(i)}$] $\sigma_p(K_1, K_2)=\emptyset,$ $\sigma_p(K_1^*, K_2^*)\neq\emptyset,$
        \item [$\mathrm{(ii)}$] $\sigma(K_1, K_2)=\overline{\triangle_H},$ $\sigma_H(K_1, K_2)=\partial\triangle_H,$
        \item [$\mathrm{(iii)}$] $\sigma_e(K_1, K_2)=\partial\triangle_H.$
    \end{enumerate}
\end{proposition}
\begin{proof}
    $\mathrm{(i)}:$ Since $K_1$ has no eigenvalues, we have $\sigma_p(K_1, K_2)=\emptyset.$ The second part follows from \cite[Corollary~6.5]{CJP2023}.

    $\mathrm{(ii)}:$ To prove this, it suffices to show that $(0,s) \in \sigma(K_1, K_2)$ for some $0<|s|<1.$
Consider the Koszul complex for the pair $(K_1,K_2-s):$
$$
0\longrightarrow H^2(\triangle_H)
\xrightarrow{\delta_1}
H^2(\triangle_H)\oplus H^2(\triangle_H)
\xrightarrow{\delta_2}
H^2(\triangle_H)
\longrightarrow0,
$$
where
$$
\delta_1(h)=\big(K_1h,(K_2-s)h\big),
\mbox{ and }
\delta_2(f,g)=(K_2-s)f-K_1g.
$$

We claim that the complex is not exact at stage $2$, that is, $\operatorname{ran}(\delta_1) \subsetneq\operatorname{ker}(\delta_2).$ Note that for \begin{align*}
    x_1=\sum_{m=0}^\infty\bar s^me_{(2m,m)},
\end{align*}
we have
\begin{align*}
    K_2^*x_1
=
\sum_{m=1}^{\infty}\bar s^{\,m} e_{(2m-2, m-1)}
=
\bar s\sum_{k=0}^{\infty}\bar s^{\,k} e_{(2k, k)}
=
\bar s\,x_1.
\end{align*}
Since $K_2$ is an isometry,
$\operatorname{ran}(K_2-s)$ is closed and 
$\operatorname{ran}(K_2-s)^\perp
=
\operatorname{ker}(K_2^*-\bar s),$ $x_1 \in \operatorname{ran}(K_2-s)^\perp.$ It now suffices to show that $K_1x_1 \in \operatorname{ran}(K_2-s).$
It is easy to see that 
\begin{align*}
    \operatorname{ran}(K_2-s)^\perp=\left\{\sum_{m,n=0}^\infty\bar s^na_me_{(m+2n,n)}: \sum_{m=0}^\infty|a_m|^2<\infty\right\}.
\end{align*}
To show that $K_1x_1 \in \operatorname{ran}(K_2-s),$ it suffices to show that $K_1x_1\perp\operatorname{ran}(K_2-s)^\perp.$
\begin{align*}
    \left\langle K_1x_1, \sum_{m,n=0}^\infty\bar s^na_me_{(m+2n,n)}\right\rangle&=\left\langle z_1\sum_{k=0}^\infty\bar s^ke_{(2k,k)}, \sum_{m,n=0}^\infty\bar s^na_me_{(m+2n,n)}\right\rangle\\&=\left\langle \sum_{k=0}^\infty\bar s^ke_{(2k+1,k+1)}, \sum_{m,n=0}^\infty\bar s^na_me_{(m+2n,n)}\right\rangle\\&=0.
\end{align*}
Hence the Koszul complex is not exact at stage $2,$ and consequently $(0,s)\in \sigma(K_1,K_2).$ Now, an application of Proposition \ref{spectrum property} together with Corollary~\ref{Harteequalbd} completes the proof.

$\mathrm{(iii)}:$ This part follows from Corollaries~\ref{essentialspectracoro}(ii) and \ref{compactessen}, together with Lemma~\ref{actionk1k2}.
\end{proof}

\section{Spectral dichotomies beyond the Hartogs triangle}
\label{further-domains}
Theorem \ref{dichotomy} and Proposition \ref{spectrum property}, together with the ideas of \cite{BCG2024}, suggest a broader spectral dichotomy principle for domains in $\mathbb C^2$. The key idea is to encode the boundary geometry of a domain through a suitable hereditary operator polynomial (for more on hereditary operator polynomials, see, e.g., \cite{AS1995,AS1996}), whose negativity, under appropriate spectral assumptions, forces the Harte spectrum onto the boundary. We now formulate this principle in a general setting.

Let $\Omega \subseteq \mathbb C^2$ be a nonempty domain and suppose that there is a real
polynomial
\begin{align*}
 P(x,y)=\sum_{j,k\geq 0}c_{jk}x^jy^k
\end{align*}
(with only finitely many nonzero coefficients) such that
\begin{equation}\label{domain-poly}
 P(|z|^2,|w|^2)>0\quad ((z,w)\in\Omega),
 \qquad
 P(|z|^2,|w|^2)=0\quad ((z,w)\in\partial\Omega).
\end{equation}
For a commuting pair $\boldsymbol{T}=(T_1,T_2)$ of bounded operators, define the
associated hereditary operator polynomial by
\begin{equation}\label{hereditary-domain-poly}
 P[\boldsymbol{T}]:=\sum_{j,k\geq0}c_{jk}
 T_1^jT_2^kT_2^{*k}T_1^{*j}.
\end{equation}
Under these assumptions, adapting the argument of Lemma~\ref{Harte spectrum} and applying Lemma~\ref{Topological} together with the Ch\={o}-Takaguchi theorem yields the following spectral dichotomy.
\begin{theorem}\label{domain-dichotomy}
Suppose that $\Omega\subseteq\mathbb C^2$ is a nonempty domain and $P$ satisfies
\eqref{domain-poly}. Let $\boldsymbol{T}=(T_1,T_2)$ be a commuting pair of bounded
operators such that
\begin{align*}
 \sigma(\boldsymbol{T})\subseteq\overline\Omega,\qquad
 \sigma_l(\boldsymbol{T})\subseteq\partial\Omega,\quad \mbox{ and }\quad
 P[\boldsymbol{T}]\leq0.
\end{align*}
Then either
\begin{align*}
 \sigma(\boldsymbol{T})=\overline\Omega
 \qquad\text{or}\qquad
 \sigma(\boldsymbol{T})\subseteq\partial\Omega.
\end{align*}
\end{theorem}

Under the hypotheses of above result whenever $\Omega$ is unbounded, the compactness of the Taylor spectrum forces $\sigma(\boldsymbol{T})\subseteq\partial\Omega$.

We next apply this observation to the generalized Hartogs triangles
\begin{align*}
 \Omega_{m,n}
 =\{(z,w)\in\mathbb D^2:|z|^m<|w|^n\},
 \qquad m,n\in\mathbb N.
\end{align*}
Note that
\begin{align*}
 \overline\Omega_{m,n}
 =\{(z,w)\in\mathbb C^2:|z|^m\leq |w|^n\leq1\}.
\end{align*}
Also, the polynomial
\begin{align*}
 P_{m,n}(x,y)=(1-y^n)(y^n-x^m)
\end{align*}
satisfies $P_{m,n}(|z|^2,|w|^2)>0$ on $\Omega_{m,n}$ and $P_{m,n}(|z|^2,|w|^2)=0$ on $\partial \Omega_{m,n}$.
Now define
\begin{align}\label{generalized-H-core}
 H_{m,n}(V_1,V_2)
 :={}&P_{m,n}[V_1,V_2]\notag\\
 ={}&V_2^nV_2^{*n}-V_1^mV_1^{*m}
      -V_2^{2n}V_2^{*2n}
      +V_1^mV_2^nV_1^{*m}V_2^{*n}.
\end{align}

\begin{theorem}\label{generalized-H-dichotomy}
Let $(V_1,V_2)$ be a pair of commuting isometries and let
$m,n\in\mathbb N$. If $H_{m,n}(V_1,V_2)\leq0$, then either
\begin{align*}
 \sigma(V_1,V_2)=\overline\Omega_{m,n}
 \qquad\text{or}\qquad
 \sigma(V_1,V_2)\subseteq\partial\Omega_{m,n}.
\end{align*}
\end{theorem}
\begin{proof}
   Put $A=V_1^m$ and $B=V_2^n$. Then $H(A,B)=H_{m,n}(V_1,V_2)\leq0$, so by the proof of Proposition~B, $A=BV_3$ for some isometry $V_3$ commuting with $B$. By polynomial spectral mapping,
\begin{align*}
\sigma(V_1^m,V_2^n)\subseteq\overline{\triangle_H},
\end{align*}
and hence $\sigma(V_1,V_2)\subseteq\overline{\Omega}_{m,n}$. Since $V_2$ is an isometry, $\sigma_l(V_1,V_2)\subseteq\overline{\mathbb D}\times\mathbb T\subseteq\partial\Omega_{m,n}$. The conclusion now follows from Theorem~\ref{domain-dichotomy} applied to $P_{m,n}$. 
\end{proof}

The same approach applies to certain two-dimensional monomial polyhedra (see \cite{BCEM2022}). For instance, for positive integers $a,b,c,d$ with $ac>bd$, consider
\begin{align*}
\Omega_{a,b,c,d}
=\{(z,w)\in\mathbb C^2:
|z|^a<|w|^b,\ |w|^c<|z|^d\}.
\end{align*}
This is a bounded Reinhardt domain in $\mathbb D^2$ with
$\mathbb T^2\subseteq\partial\Omega_{a,b,c,d}$.
Since
\begin{align*}
P_{a,b,c,d}(x,y)=(y^b-x^a)(x^d-y^c)
\end{align*}
is positive on the domain and vanishes on its boundary, Theorem~\ref{domain-dichotomy} yields a spectral dichotomy for commuting isometries under the corresponding hereditary inequality and spectral containment assumption.

These examples highlight the broader applicability of the method to domains whose boundary geometry admits a suitable hereditary operator polynomial. Since the argument relies on the Ch\={o}-Takaguchi theorem, it is restricted to two variables.

\noindent \textbf{Acknowledgments:}  The author thanks the anonymous referee for the careful reading and helpful suggestions that clarified the significance of the results and their extensions to certain monomial polyhedra. I also sincerely thank Dr. Paramita Pramanick for her constant encouragement and support. The research of the author is supported
by a post-doctoral fellowship provided by the National Board for Higher Mathematics
(NBHM), India (Order No: 0204/37(2)/2024/NBHM/R\&D-II/16542, dated November 22, 2024).
{}


\begin{thebibliography}{}
\bibitem{AS1995}
J. Agler and M. Stankus, $m$-isometric transformations of Hilbert space. I, \textit{Integral Equations Operator Theory} {\bf 21} (1995), no.~4, 383--429.
\bibitem{AS1996} J. Agler and M. Stankus, $m$-isometric transformations of Hilbert space. III, \textit{Integral Equations Operator Theory} {\bf 24} (1996), no.~4, 379--421.
\bibitem{BCEM2022} C. Bender, D. Chakrabarti, L. Edholm, and M. Mainkar, $L^p$-regularity of the Bergman projection on quotient domains, \textit{Canad. J. Math.} {\bf 74} (2022), no.~3, 732-772.
\bibitem{BCG2024} S. Bera, S. Chavan and S. Ghara, A spectral dichotomy for commuting $m$-isometries with negative core operator, \textit{Linear Algebra Appl.} {\bf 688} (2024), 244-255.

\bibitem{BRK2022} T. Bhattacharyya, S. Rastogi and U. Vijaya~Kumar, The joint spectrum for a commuting pair of isometries in certain cases,\textit{ Complex Anal. Oper. Theory} {\bf 16} (2022), no.~6, Paper No. 83, 39 pp.
\bibitem{CJP2023}S. Chavan, S. Jain and P. Pramanick, Operator theory on generalized Hartogs triangles, \textit{Res. Math. Sci.} {\bf 10} (2023), no.~3, Paper No. 34, 39 pp.
\bibitem{CT1981} M. Ch\={o} and M. Takaguchi, Boundary of Taylor's joint spectrum for two commuting operators, \textit{Sci. Rep. Hirosaki Univ.} {\bf 28} (1981), no.~1, 1--4.
\bibitem{C1997} J.~B. Conway, {\it A course in functional analysis}, Springer-Verlag, New York, 1997. 
\bibitem{C1988} R.~E. Curto, Applications of several complex variables to multiparameter spectral theory, in {\it Surveys of some recent results in operator theory, Vol.\ II}, 25--90, Pitman Res. Notes Math. Ser., 192, Longman Scientific \& Technical, Harlow, 1988.
\bibitem{C1981} R.~E. Curto, Fredholm and invertible $n$-tuples of operators. The deformation problem, \textit{Trans. Amer. Math. Soc.} {\bf 266} (1981), no.~1, 129--159.
\bibitem{D1966} R.~G. Douglas, On majorization, factorization, and range inclusion of operators on Hilbert space, \textit{Proc. Amer. Math. Soc.} {\bf 17} (1966), 413--415.
\bibitem{H1988} R.~E. Harte, {\it Invertibility and singularity for bounded linear operators}, Monographs and Textbooks in Pure and Applied Mathematics, 109, Dekker, New York, 1988.
\bibitem{HQY2015} W. He, Y. Qin and R. Yang, Numerical invariants for commuting isometric pairs, \textit{Indiana Univ. Math. J.} {\bf 64} (2015), 1-19.
\bibitem{JP2025} S. Jain and P. Pramanick, Toeplitz operators on the $n$-dimensional Hartogs triangle, \textit{J. Operator Theory} {\bf 94} (2025), no.~2, 513--526.
\bibitem{M2021} A. Monguzzi, Holomorphic function spaces on the Hartogs triangle, \textit{Math. Nachr.} {\bf 294} (2021), no.~11, 2209-2231.
\bibitem{M1993} V. M\"uller, The S\l odkowski spectra and higher Shilov boundaries, \textit{Studia Math.} {\bf 105} (1993), no.~1, 69--75.
\bibitem{T1970}J.~L. Taylor, A joint spectrum for several commuting operators, \textit{J. Functional Analysis} {\bf 6} (1970), 172-191.

\end{thebibliography}
\end{document}